\documentclass[11pt,a4paper,reqno]{amsart}

\usepackage[T1]{fontenc}
\usepackage{mathrsfs}
\usepackage{amsmath,amssymb,amsfonts,amsthm}
\usepackage{latexsym,bm,amscd,amsbsy}
\usepackage{fancyhdr,graphicx}
\usepackage{indentfirst}
\usepackage{float,subfigure,epsfig}
\usepackage{xcolor}
\usepackage{overpic,mathtools,xfrac,booktabs}
\usepackage{pgfplots}
\usetikzlibrary{arrows.meta}
\pgfplotsset{compat=1.18}
\usepackage{enumerate}
\usepackage[hidelinks]{hyperref}

\makeatletter
\def\mark@size{\fontsize{6}{7}\selectfont}
\makeatother
\makeatletter
\let\paper@setaddresses\@setaddresses
\renewcommand{\@setaddresses}{%
  \begingroup\setlength{\parskip}{0pt}%
  \paper@setaddresses\endgroup}
\makeatother

\newtheorem{theorem}{Theorem}
\newtheorem{proposition}[theorem]{Proposition}

\newtheorem{lemma}[theorem]{Lemma}

\newtheorem{definition}[theorem]{Definition}

\theoremstyle{definition}

\title[Period functions of quasilinear equations]
{Period functions of quasilinear equations involving the $p$-Laplace operator}
\author[C. Liu]{Changjian Liu}
\author[H. Liu]{Hongpu Liu}
\author[R. Tian]{Renhao Tian}
\address{School of Mathematics (Zhuhai), Sun Yat-sen University,
         Zhuhai, 519082, China}
\email[Changjian Liu]{liuchangj@mail.sysu.edu.cn}
\email[Hongpu Liu]{liuhp28@mail2.sysu.edu.cn}
\email[Renhao Tian]{tianrh5@mail.sysu.edu.cn}
\thanks{Corresponding author: Hongpu Liu.}
\date{}
\hypersetup{
  pdftitle={Period functions of a quasilinear equations involving the \texorpdfstring{$p$}{p}-Laplace operator},
  pdfauthor={Changjian Liu; Hongpu Liu; Renhao Tian}
}

\begin{document}

\begin{abstract}
We study the period function of positive periodic solutions of the quasilinear equation 
$$\bigl(\phi_p(w')\bigr)'+\phi_q(w)-\phi_p(w)=0,$$
where $q>p>1$, $\phi_r(s)=|s|^{r-2}s$ and $w\mapsto(\phi_p(w'))'$ is the $p$-Laplace operator. 
For $1<p<2$, we prove that the period function has exactly one critical point, 
which is a nondegenerate    global minimum.
Together with known monotonicity results established by Yagasaki (J. Differential Equations, 2013) and Benguria et al. (Nonlinear Anal., 2016) for $p=2$, and by
Dolbeault et al. (Bull. Lond. Math. Soc., 2026) for $p>2$,
our result completes the classification of the monotonicity and critical points of the period function for all \(q>p>1\).
\end{abstract}

\maketitle
 
\section{Introduction and main result}
The study of interpolation inequalities in the Sobolev space $W^{1,p}(\mathbb S^1)$ naturally leads to nonlinear differential equations involving the $p$-Laplace operator (cf. \cite{DGM20,DGM26}).
A model problem is to determine the best constant $\mu(\lambda)$ in
$$\|f'\|_{L^p(\mathbb S^1)}^2+\lambda\|f\|_{L^p(\mathbb S^1)}^2 \ge \mu(\lambda)\|f\|_{L^q(\mathbb S^1)}^2,
\qquad f\in W^{1,p}(\mathbb S^1),$$
where $\mathbb S^1$ is the unit circle, $q>p>1$ and $\lambda>0$.
For a positive nonconstant function attaining
equality in this inequality, the Euler--Lagrange
equation can be reduced, by rescaling the function
and the independent variable, to the following
quasilinear differential equation:
\begin{equation}\label{eq:ode1}
\bigl(\phi_p(w')\bigr)'
+\phi_q(w)-\phi_p(w)=0,
\qquad q>p>1,
\end{equation}
where $\phi_r(s)=|s|^{r-2}s$ and
$\bigl(\phi_p(w')\bigr)'$ is the $p$-Laplace operator.
Since the rescaling also changes the period, the
periods of positive solutions of \eqref{eq:ode1}
are relevant to the associated variational problem.
In this paper, we study how the minimal period of
these solutions varies with their energy.

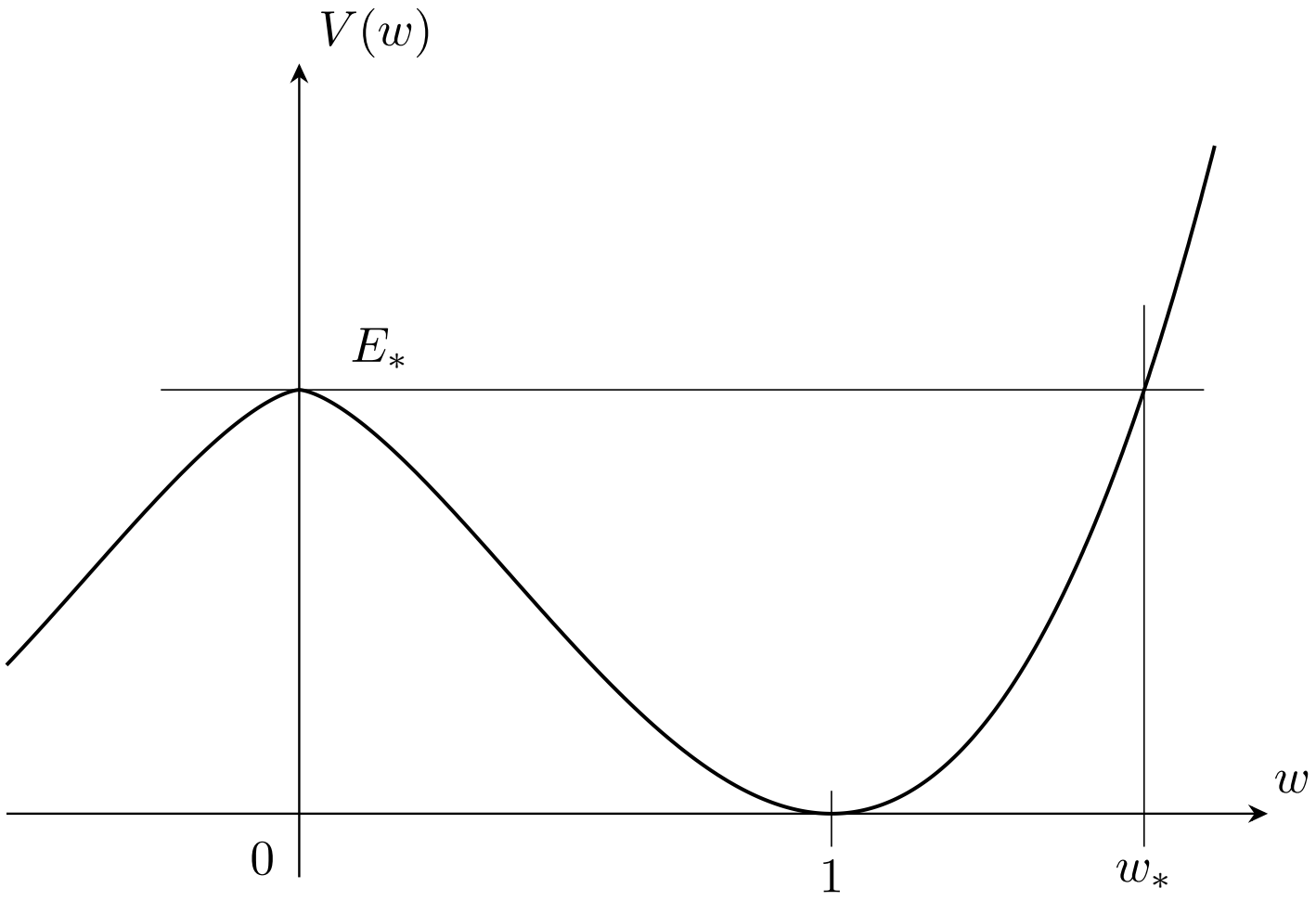
\begin{figure}[t]
\centering
\begin{tikzpicture}[font=\small]
\begin{axis}[
  scale only axis,
  width=0.62\textwidth,
  height=0.40\textwidth,
  xmin=-0.55,
  xmax=1.82,
  ymin=-0.05,
  ymax=0.59,
  axis lines=middle,
  axis line style={
    line width=0.45pt,
    -{Stealth[length=4pt,width=3.7pt]}
  },
  xtick=\empty,
  ytick=\empty,
  clip=false,
  every axis plot/.append style={
    black,
    line width=0.75pt
  },
]
\addplot[domain=-0.55:0,samples=151]
  {(abs(x)^(3/2)-1)^2/3};
\addplot[domain=0:1,samples=301]
  {(x^(3/2)-1)^2/3};
\addplot[domain=1:1.72,samples=251]
  {(x^(3/2)-1)^2/3};

\draw[black,line width=0.3pt]
  (axis cs:-0.26,0.3333333333)
  -- (axis cs:1.70,0.3333333333);
\draw[black,line width=0.3pt]
  (axis cs:1.587401052,-0.026)
  -- (axis cs:1.587401052,0.40);
\draw[black,line width=0.3pt]
  (axis cs:1,-0.026)
  -- (axis cs:1,0.018);

\pgfmathsetmacro{\energyLevel}{1/9}
\pgfmathsetmacro{\turningMinus}{(1-sqrt(3*\energyLevel))^(2/3)}
\pgfmathsetmacro{\turningPlus}{(1+sqrt(3*\energyLevel))^(2/3)}

\node[anchor=south west,inner sep=1pt]
  at (axis cs:0.025,0.59) {$V(w)$};
\node[anchor=south west,inner sep=1pt]
  at (axis cs:1.82,0.012) {$w$};
\node[anchor=south west,inner sep=1pt]
  at (axis cs:0.085,0.345) {$E_*$};
\node[anchor=north east,inner sep=1pt]
  at (axis cs:-0.035,-0.018) {$0$};
\node[anchor=north,inner sep=1pt]
  at (axis cs:1,-0.032) {$1$};
\node[anchor=north,inner sep=1pt]
  at (axis cs:1.587401052,-0.032) {$w_*$};
\end{axis}
\end{tikzpicture}
\caption{A sketch of $V(w)$.}
\label{fig:potentialV}
\end{figure}

Equation \eqref{eq:ode1} has the conserved energy $E=|w'|^p/p'+V(w)$,
where $p'=p/(p-1)$ is the H\"older conjugate of $p$ and
$$
V(w)=\frac{|w|^q}{q}
-\frac{|w|^p}{p}
+\frac1p-\frac1q.
$$
The potential $V(w)$ satisfies
$$
V'(0)=V(1)=V'(1)=0,
\qquad
V''(1)=q-p>0,
$$
and
$$
V(0)=V(w_*)=E_*:=\frac1p-\frac1q,
\qquad
w_*=\left(\frac qp\right)^{1/(q-p)}.
$$
Moreover, $V$ is strictly decreasing on $(0,1)$
and strictly increasing on $(1,w_*)$.
Its shape is illustrated in Figure~\ref{fig:potentialV}.

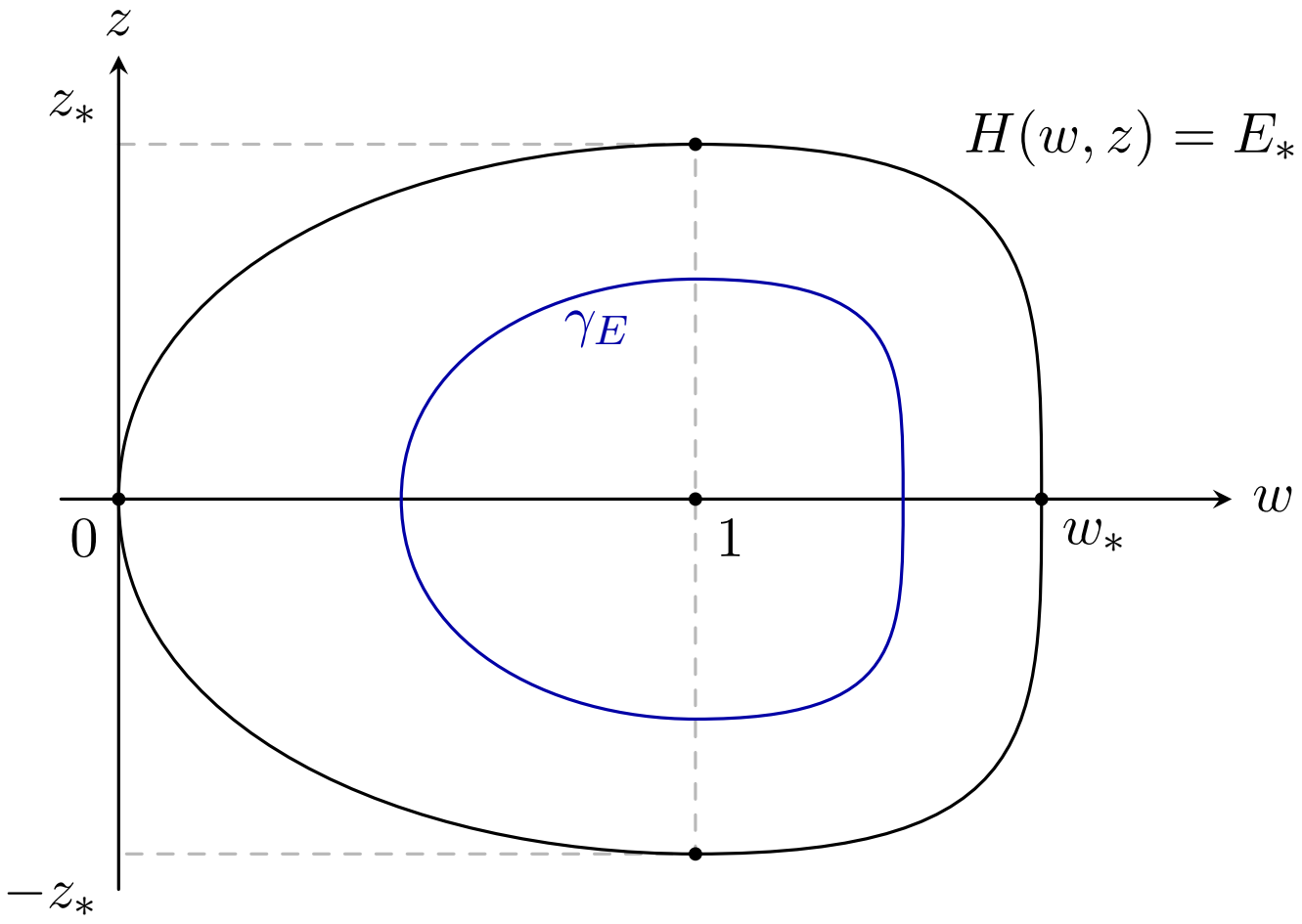
\begin{figure}[htbp]
\centering
\begingroup\color{black}
\begin{tikzpicture}[x=3.9cm,y=2.4cm,>=stealth,line width=.6pt,
  line cap=round,line join=round]
  \draw[gray!55,dashed]
    (0,1)--(1,1)--(1,-1)--(0,-1);
  \draw[->] (-.1,0)--(1.93,0) node[right] {$w$};
  \draw[->] (0,-1.1)--(0,1.25) node[above] {$z$};
  \foreach \a/\b/\r/\c in {0/1/1.6/black,
                           .49/.62/1.36/blue!65!black}
    \foreach \s in {-1,1}
      \draw[\c] (\a,0)
        .. controls (\a,{.65*\s*\b}) and ({(1+\a)/2},{\s*\b}) .. (1,{\s*\b})
        .. controls (\r,{\s*\b}) and (\r,{.65*\s*\b}) .. (\r,0);
  \foreach \x/\y in {0/0,1/0,1.6/0,1/1,1/-1}
    \fill (\x,\y) circle (1.3pt);
  \node[below left] at (0,0) {$0$};
  \node[below right] at (1,0) {$1$};
  \node[below right] at (1.6,0) {$w_*$};
  \node[above left] at (0,1) {$z_*$};
  \node[below left] at (0,-1) {$-z_*$};
  \node[blue!65!black] at (.83,.48) {$\gamma_E$};
  \node[above right] at (1.43,.88) {$H(w,z)=E_*$};
\end{tikzpicture}
\endgroup
{
\caption{Schematic phase portrait of the period annulus $\mathcal P$.
The outer boundary lies on $H(w,z)=E_*$, and the blue closed curve is
a periodic orbit $\gamma_E$, $0<E<E_*$, surrounding $(1,0)$.}
\label{fig:period-annulus}
}
\end{figure}

In the phase plane $(w,\phi_p(w'))$, the energy level
$E=E_*$ contains a homoclinic loop attached to $(0,0)$
in the half-plane $w\ge0$.
Its interior is filled with positive periodic orbits
surrounding $(1,0)$.
These orbits form a \textit{period annulus $\mathcal P$} (see Figure \ref{fig:period-annulus}), parametrized by the energy levels $0<E<E_*$.
We denote by $T(E)$ the minimal period of the orbit
with energy $E$.
The map $E\mapsto T(E)$ is called the \textit{period function}, which is an important object of study in the qualitative theory of differential equations.
Our interest is in the monotonicity of $T$ and its
\textit{critical points}, that is, the energies at which
$T'(E)=0$.
The monotonicity of period functions has been extensively studied (cf.~\cite{Ch87,CW86,FGG04,LLLW22,Schaaf}).
Their critical points, including their number
and bifurcations, have also received considerable
attention (cf.~\cite{CJ89,CS86,GGMM97,GV14,MRV17,MMV06,MV09}).

For $p=2$, equation
\eqref{eq:ode1} reduces to
$$
w''+w^{q-1}-w=0,
\qquad q>2.
$$
Yagasaki \cite{Yagasaki} proved that $T(E)$ is
increasing on $(0,E_*)$ for every $q>2$.
Benguria, Depassier and Loss \cite{BDL} later
gave a simplified proof.
More recently, Dolbeault, Garc\'ia-Huidobro and
Man\'asevich \cite[Theorem~1.3]{DGM26} extended
this monotonicity result for equation \eqref{eq:ode1} to $2<p<q$.
They also showed that $T(E)$ tends to $0$ as
$E\to0^+$ and to $+\infty$ as $E\to E_*^-$.

The case $1<p<2$ was left open in \cite{DGM26}.
The numerical computations in the same paper
showed that the monotonicity properties of $T(E)$ in
this case differ from the case $p>2$ (cf.~\cite[p.~4]{DGM26}).
We resolve this open case by studying the critical points of the period function.

Our result is as follows:
\newpage
\begin{theorem}\label{thm:main}
Let $1<p<2$ and $q>p$, and consider the positive periodic solutions of equation \eqref{eq:ode1}. Then $T(E)$ has a unique critical point $E_c\in(0,E_*)$.
It is strictly decreasing on $(0,E_c)$ and strictly increasing on
$(E_c,E_*)$. Moreover, $T''(E_c)>0$.
\end{theorem}

Together with the known monotonicity results
for $p\ge2$, Theorem~\ref{thm:main} completes
the classification of the monotonicity and
critical points of the period function for
all $q>p>1$.
The classification is summarized in
Table~\ref{tab:classification}.

\begin{table}[htbp]
\centering
\caption{Behavior of the period function for $q>p>1$.}
\label{tab:classification}
\begin{tabular}{cccc}
\toprule
Range
& $\displaystyle\lim_{E\to0^+}T(E)$
& $\displaystyle\lim_{E\to E_*^-}T(E)$
& Behavior \\
\midrule
$1<p<2$
& $+\infty$
& $+\infty$
& Decreasing then increasing \\
$p=2$
& $\dfrac{2\pi}{\sqrt{q-2}}$
& $+\infty$
& Increasing \cite{BDL,Yagasaki} \\
$2<p$
& $0$
& $+\infty$
& Increasing \cite{DGM26} \\
\bottomrule
\end{tabular}
\end{table}

The proof is based on an integral
representation of $T'(E)$.
We show that the auxiliary function appearing
in this representation has exactly one zero
and is strictly increasing beyond that zero.
These properties yield the uniqueness and
nondegeneracy of the critical point.

The paper is organized as follows.
Section~2 develops the integral representation
and the auxiliary results needed for the proof.
Section~3 proves Theorem~\ref{thm:main}.

\section{Auxiliary results}

Throughout this section, let $1<p<2$, $q>p$, and $p'=p/(p-1)$.
Set $z=\phi_p(w')$, and consider $w>0$. Then equation \eqref{eq:ode1} is equivalent to the planar system
\begin{equation*}
 \dot w=G'(z),\qquad \dot z=-V'(w),
\end{equation*}
where
\[
 V(w)=\frac{w^q}{q}-\frac{w^p}{p}+\frac1p-\frac1q,
 \qquad G(z)=\frac{|z|^{p'}}{p'}.
\]
Its first integral is $H(w,z)=V(w)+G(z)$. For $0<E<E_*$, let $\gamma_E$ be the periodic oval $H(w,z)=E$, oriented clockwise in the direction of the flow, and let $T(E)$ be its minimal period. Thus
\[
 T(E)=\oint_{\gamma_E}\frac{dw}{G'(z)}.
\]

Let $I_1$ and $I_2$ denote the projections of the period annulus
$\mathcal P$ onto the $w$- and $z$-axes, respectively. These intervals are given by
\[
 I_1=(0,w_*),\qquad I_2=(-z_*,z_*),
\]
where $z_*=(p'E_*)^{1/p'}$. Indeed, the outer boundary of $\mathcal P$ lies on the energy level $H(w,z)=E_*$. Since $V(w)\geq0$ on $[0,w_*]$ and $V(1)=0$, the largest value
of $|z|$ on this boundary is attained at $w=1$ and is determined by
$G(z_*)=E_*$. Thus $z_*$ is the positive endpoint of the
$z$-coordinate projection of $\mathcal P$. Note that
\[
 (w-1)V'(w)>0\quad\text{for }w\in I_1\setminus\{1\},
 \qquad
 zG'(z)>0\quad\text{for }z\in I_2\setminus\{0\}.
\]

To obtain the properties of the period function $T(E)$, we need the following results.
\begin{lemma}\label{lem:parts}
Let $a(w)$ be an analytic function on $I_1$ with $a(1)=0$, and let $b(z)$ be a function
on $I_2\setminus\{0\}$ such that $G'(z)b(z)$ extends continuously to $I_2$.
If $\widehat b(z)\in C^1(I_2)$ satisfies $\widehat b'(z)=G'(z)b(z)$, then
\[
 \oint_{\gamma_E}a(w)b(z)\,dw
 =\oint_{\gamma_E}\left(\frac a{V'}\right)'(w)
                  \widehat b(z)\,dw.
\]
\end{lemma}

\begin{proof}
Since $a(1)=0$ and $V'(w)$ has a simple zero at $w=1$, $a(w)/V'(w)$ extends analytically at $w=1$, where
\[
 \lim_{w\to1}\frac{a(w)}{V'(w)}
 =\frac{a'(1)}{V''(1)}
 =\frac{a'(1)}{q-p}.
\]
We adopt the argument in
\cite[Lemma~2.1]{VZ2020}. Since $V(w)+G(z)=E$ on $\gamma_E$, we have $V'(w)\,dw+G'(z)\,dz=0$.
Hence, along $\gamma_E$,
\begin{align*}
d\left(\frac{a(w)}{V'(w)}\widehat b(z)\right)
&=\left(\frac a{V'}\right)'(w)\widehat b(z)\,dw
  +\frac{a(w)}{V'(w)}G'(z)b(z)\,dz\\
&=\left[
  \left(\frac a{V'}\right)'(w)\widehat b(z)
  -a(w)b(z)
  \right]\,dw.
\end{align*}
Consequently,
\[
\oint_{\gamma_E}a(w)b(z)\,dw
=
\oint_{\gamma_E}
\left(\frac a{V'}\right)'(w)\widehat b(z)\,dw.
\]
\end{proof}

To reduce the integral defining $T(E)$ over the closed orbit
$\gamma_E$ to an integral over a single arc, we adopt the
construction of Villadelprat and Zhang
\cite[Section~2]{VZ2020} and introduce two involutions,
$\sigma_1$ and $\sigma_2$, associated with $V(w)$ and $G(z)$,
respectively.

Let $\sigma_1:I_1\to I_1$ be an analytic involution
characterized by
\[
 V(\sigma_1(w))=V(w),\qquad \sigma_1(1)=1,
 \qquad (w-1)(\sigma_1(w)-1)<0\quad(w\ne1).
\]
In particular,
\[
 \sigma_1\circ\sigma_1=\mathrm{id},\qquad \sigma_1'<0,
 \qquad V'(\sigma_1(w))\sigma_1'(w)=V'(w).
\]
Similarly, let $\sigma_2:I_2\to I_2$ be an analytic involution
characterized by
\[
 G(\sigma_2(z))=G(z),\qquad \sigma_2(0)=0,
 \qquad z\sigma_2(z)<0\quad(z\ne0).
\]
Since $G$ is even, we have $\sigma_2(z)=-z$ for all $z\in I_2$.
In particular,
\[
 \sigma_2\circ\sigma_2=\mathrm{id},\qquad \sigma_2'=-1<0,
 \qquad G'(\sigma_2(z))\sigma_2'(z)=G'(z).
\]

\begin{figure}[htbp]
\centering
\includegraphics[width=0.55\linewidth]{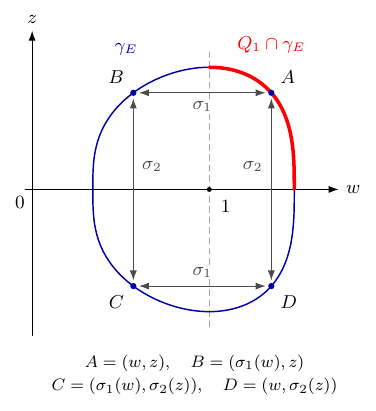}
\caption{The involutions associated with $V(w)$ and $G(z)$.}
\label{fig:involution-pairing}
\end{figure}

Figure~\ref{fig:involution-pairing} illustrates the geometric
meaning of these involutions. The transformation
$(w,z)\mapsto(\sigma_1(w),z)$ maps $A$ to $B$ and $D$ to $C$,
whereas $(w,z)\mapsto(w,\sigma_2(z))$ maps $A$ to $D$
and $B$ to $C$. Both transformations preserve the energy
$H(w,z)=V(w)+G(z)$ and therefore map $\gamma_E$ onto itself.
By applying the corresponding changes of variables on the
four arcs determined by the lines $w=1$ and $z=0$,
we can rewrite the integral over $\gamma_E$ as an integral
over $Q_1\cap\gamma_E$, where $Q_1:=\{(w,z):w>1,\ z>0\}.$

To carry out this reduction, we recall the following
definition from \cite[Definition~2.5]{VZ2020}.

\begin{definition}[{\cite[Definition~2.5]{VZ2020}}]
For $i\in\{1,2\}$, let $f$ be a continuous function on $I_i$. The $\sigma_i$-even part
of $f$ is defined by
\[
 P_{\sigma_i}(f)(s):=\frac{f(s)-f(\sigma_i(s))\sigma_i'(s)}2.
\]
We say that $f$ is $\sigma_i$-even if $P_{\sigma_i}(f)=f$.
\end{definition}

The following differentiation formula is analogous to
\cite[Lemma~2.2]{VZ2020}. A direct proof is included because
$G(z)$ need not be analytic at $z=0$.

\begin{lemma}\label{lem:derivative}
Let $R$ and $S$ be real analytic functions on $I_1$ and
$I_2$, respectively. Then, for every $E\in(0,E_*)$.
\[
\frac{d}{dE}
\oint_{\gamma_E}R(w)S(z)\,dw
=
\oint_{\gamma_E}
R(w)\frac{S'(z)}{G'(z)}\,dw,
\]
\end{lemma}

\begin{proof}
We adopt the Gelfand--Leray differentiation formula, as in the proof of \cite[Lemma~2.2]{VZ2020}.
Since $p'>2$, the Hamiltonian $H(w,z)=V(w)+G(z)$ belongs
to $C^2(I_1\times I_2)$. Moreover, its gradient does not
vanish on the period annulus $\mathcal P$. Set $D(w,z):=[V'(w)]^2+[G'(z)]^2,$
which is positive on $\mathcal P$, and define
\[
\omega:=R(w)S(z)\,dw,
\qquad
\eta:=
\frac{R(w)S'(z)}{D(w,z)}
\bigl(G'(z)\,dw-V'(w)\,dz\bigr).
\]
The one-form $\eta$ is of class $C^1$ on $\mathcal P$,
and a direct calculation gives
\[
d\omega
=
R(w)S'(z)\,dz\wedge dw
=
dH\wedge\eta.
\]
Therefore, the differentiable version of the Gelfand--Leray formula yields
\[
\frac{d}{dE}\oint_{\gamma_E}R(w)S(z)\,dw
=
\oint_{\gamma_E}\eta.
\]
Along $\gamma_E$, the identity $H(w,z)=E$ implies $V'(w)\,dw+G'(z)\,dz=0.$
Consequently, on $\gamma_E\cap\{z\ne0\}$,
\[
\begin{aligned}
\eta
=
\frac{R(w)S'(z)}{D(w,z)}
\left(G'(z)+\frac{[V'(w)]^2}{G'(z)}\right)dw
=
R(w)\frac{S'(z)}{G'(z)}\,dw.
\end{aligned}
\]
Near either turning point, $V'(w)\ne0$, and the same
energy identity gives
\[
R(w)\frac{S'(z)}{G'(z)}\,dw
=
-\frac{R(w)S'(z)}{V'(w)}\,dz.
\]
The expression on the right extends continuously through
$z=0$. Hence the restricted one-form
$R(w)S'(z)\,dw/G'(z)$ extends continuously along
$\gamma_E$ and coincides with $\eta$ everywhere on the
oval.
\end{proof}

Using these involutions, we obtain the following proposition.
\begin{proposition}\label{prop:pairing}
Let $a(w)\in C(I_1)$ and $b(z)\in C(I_2)$. Then
\begin{align*}
 \oint_{\gamma_E}a(w)b(z)\frac{dw}{G'(z)}
 =4\int_{Q_1\cap\gamma_E}P_{\sigma_1}(a)(w)P_{\sigma_2}(b)(z)
                         \frac{dw}{G'(z)}.
\end{align*}
\end{proposition}

\begin{proof}
We adopt the proof method for \cite[Proposition~2.7(a)]{VZ2020}.
Decompose $\gamma_E$ into the four arcs
\[
 \gamma_1=\gamma_E\cap\{w>1,\ z>0\},
 \qquad
 \gamma_2=\gamma_E\cap\{w<1,\ z>0\},
\]
\[
 \gamma_3=\gamma_E\cap\{w<1,\ z<0\},
 \qquad
 \gamma_4=\gamma_E\cap\{w>1,\ z<0\}.
\]
With the orientations induced by the flow, we write $\gamma_E=\gamma_1+\gamma_4+\gamma_3+\gamma_2.$
Consider the maps $\psi_1(w,z)=(\sigma_1(w),z),\ \psi_2(w,z)=(w,\sigma_2(z)).$ The identities $V(\sigma_1(w))=V(w),\ G(\sigma_2(z))=G(z)$ show that both maps preserve the energy and map $\gamma_E$ onto itself. Moreover, since $\sigma_1'<0$ and $\sigma_2'<0$,
both maps reverse its orientation.

First, we combine the left and right halves of the oval.
The map $\psi_1$ sends $\gamma_2$ onto $\gamma_1$ and
$\gamma_3$ onto $\gamma_4$, reversing the induced orientations. Under the substitution $w=\sigma_1(u),\ z=v, \ dw=\sigma_1'(u)\,du,$ we obtain
\[
\begin{aligned}
 \int_{\gamma_2}a(w)b(z)\frac{dw}{G'(z)}
 &=
 -\int_{\gamma_1}
 a(\sigma_1(u))\sigma_1'(u)b(v)\frac{du}{G'(v)},\\
 \int_{\gamma_3}a(w)b(z)\frac{dw}{G'(z)}
 &=
 -\int_{\gamma_4}
 a(\sigma_1(u))\sigma_1'(u)b(v)\frac{du}{G'(v)}.
\end{aligned}
\]
Here the minus signs come from the reversal of
orientation. Adding these two identities, we obtain
\[
 \int_{\gamma_3+\gamma_2}
 a(w)b(z)\frac{dw}{G'(z)}
 =
 -\int_{\gamma_1+\gamma_4}
 a(\sigma_1(u))\sigma_1'(u)b(v)\frac{du}{G'(v)}.
\]

Now, we rename the integration variables $(u,v)$ as
$(w,z)$. Then we obtain
\[
\begin{aligned}
 \oint_{\gamma_E}a(w)b(z)\frac{dw}{G'(z)}
 &=
 \int_{\gamma_1+\gamma_4}
 a(w)b(z)\frac{dw}{G'(z)}
 +
 \int_{\gamma_3+\gamma_2}
 a(w)b(z)\frac{dw}{G'(z)}\\
 &=
 \int_{\gamma_1+\gamma_4}
 a(w)b(z)\frac{dw}{G'(z)}
 -
 \int_{\gamma_1+\gamma_4}
 a(\sigma_1(w))\sigma_1'(w)b(z)\frac{dw}{G'(z)}\\
 &=
 \int_{\gamma_1+\gamma_4}
 \bigl[a(w)-a(\sigma_1(w))\sigma_1'(w)\bigr]
 b(z)\frac{dw}{G'(z)}.
\end{aligned}
\]
By the definition of $P_{\sigma_1}$, $a(w)-a(\sigma_1(w))\sigma_1'(w)
 =2P_{\sigma_1}(a)(w).$
Consequently,
\begin{equation}\label{q1}
 \oint_{\gamma_E}a(w)b(z)\frac{dw}{G'(z)}
 =
 2\int_{\gamma_1+\gamma_4}
 P_{\sigma_1}(a)(w)b(z)\frac{dw}{G'(z)}.
\end{equation}

Next, we combine the upper and lower arcs on the right.
Differentiating $G(\sigma_2(z))=G(z)$ gives $G'(\sigma_2(z))\sigma_2'(z)=G'(z).$
Hence
\[
 \frac{1}{G'(\sigma_2(z))}
 =\frac{\sigma_2'(z)}{G'(z)},
 \qquad z\ne0.
\]

Since $\psi_2$ maps $\gamma_4$ onto $\gamma_1$ with
the opposite orientation, the substitution $w=u,\ z=\sigma_2(v),\ dw=du$ yields
\[
 \int_{\gamma_4}
 P_{\sigma_1}(a)(w)b(z)\frac{dw}{G'(z)}
 =
 -\int_{\gamma_1}
 P_{\sigma_1}(a)(u)b(\sigma_2(v))
 \frac{du}{G'(\sigma_2(v))}.
\]
Using
\[
 \frac{1}{G'(\sigma_2(v))}
 =\frac{\sigma_2'(v)}{G'(v)},
\]
we obtain
\[
 \int_{\gamma_4}
 P_{\sigma_1}(a)(w)b(z)\frac{dw}{G'(z)}
 =
 -\int_{\gamma_1}
 P_{\sigma_1}(a)(u)b(\sigma_2(v))\sigma_2'(v)
 \frac{du}{G'(v)}.
\]
Thus the factor $\sigma_2'(v)$ arises from rewriting
the denominator $G'(\sigma_2(v))$. Renaming $(u,v)$ as $(w,z)$ and adding the integral
over $\gamma_1$, we find
\[
\begin{aligned}
 \int_{\gamma_1+\gamma_4}
 P_{\sigma_1}(a)(w)b(z)\frac{dw}{G'(z)}&=
 \int_{\gamma_1}
 P_{\sigma_1}(a)(w)b(z)\frac{dw}{G'(z)}-
 \int_{\gamma_1}
 P_{\sigma_1}(a)(w)b(\sigma_2(z))\sigma_2'(z)
 \frac{dw}{G'(z)}\\
 &=
 \int_{\gamma_1}
 P_{\sigma_1}(a)(w)
 \bigl[b(z)-b(\sigma_2(z))\sigma_2'(z)\bigr]
 \frac{dw}{G'(z)}.
\end{aligned}
\]
By the definition of $P_{\sigma_2}$, $b(z)-b(\sigma_2(z))\sigma_2'(z)
 =2P_{\sigma_2}(b)(z).$ It follows that
\begin{equation}\label{q2}
 \int_{\gamma_1+\gamma_4}
 P_{\sigma_1}(a)(w)b(z)\frac{dw}{G'(z)}
 =
 2\int_{\gamma_1}
 P_{\sigma_1}(a)(w)P_{\sigma_2}(b)(z)
 \frac{dw}{G'(z)}.
\end{equation}
Finally, substituting \eqref{q2} into \eqref{q1}, we obtain
\[
 \oint_{\gamma_E}a(w)b(z)\frac{dw}{G'(z)}
 =
 4\int_{\gamma_1}
 P_{\sigma_1}(a)(w)P_{\sigma_2}(b)(z)
 \frac{dw}{G'(z)}.
\]
This completes the proof of
Proposition~\ref{prop:pairing}.
\end{proof}

Set
\[
 \ell_1(w)=\frac{V(w)}{V'(w)},\qquad
 \ell_2(z)=\frac{G(z)}{G'(z)}=\frac z{p'}.
\]
The functions $\ell_1(w)$ and $\ell_2(z)$ extend smoothly through $w=1$ and $z=0$, respectively, where
\[
 \ell_1(1)=0,\qquad \ell_1'(1)=\frac12,
 \qquad \ell_2'(z)=\frac1{p'}.
\]
Now, we can derive the integral representation of $T'(E)$ according to the methods of proof of \cite[Theorem~3.1]{LLW2022} and \cite[Lemma~2.3 and Proposition~2.7(a)]{VZ2020}.

\begin{lemma}
\label{lem:period}
For every $E\in(0,E_*)$, we have
\begin{equation}\label{eq:paired-period-derivative}
 ET'(E)=4\int_{Q_1\cap\gamma_E}
 P_{\sigma_1}\!\left(\ell_1'-\frac1p\right)(w)\frac{dw}{G'(z)}.
\end{equation}
\end{lemma}

\begin{proof}
Since $V(w)+G(z)=E$ on $\gamma_E$,
\[
 ET(E)=\oint_{\gamma_E}\frac{V(w)}{G'(z)}\,dw
       +\oint_{\gamma_E}\ell_2(z)\,dw.
\]
Apply Lemma~\ref{lem:parts} with $a(w)=V$, $b(z)=1/G'$, and
$\widehat b(z)=z$. This gives
\[
 ET(E)=\oint_{\gamma_E}\ell_1'(w)z\,dw
       +\oint_{\gamma_E}\ell_2(z)\,dw.
\]
Differentiating both sides and applying Lemma~\ref{lem:derivative}
to each integral, we obtain
\[
 T(E)+ET'(E)
 =\oint_{\gamma_E}\ell_1'(w)\frac{dw}{G'(z)}
  +\oint_{\gamma_E}\ell_2'(z)\frac{dw}{G'(z)}.
\]
Subtracting $T(E)$ and using $\ell_2'=1/p'$ and $1/p+1/p'=1$, we obtain
\[
 ET'(E)=\oint_{\gamma_E}
       \left(\ell_1'(w)-\frac1p\right)\frac{dw}{G'(z)}.
\]
Applying Proposition~\ref{prop:pairing} with $a(w)=\ell_1'-1/p$ and $b(z)\equiv1$, we now obtain \eqref{eq:paired-period-derivative}, since $P_{\sigma_2}(1)=1$.
\end{proof}

Define
\begin{equation*}
 \mathcal B(w):=P_{\sigma_1}\!\left(\ell_1'-\frac1p\right)(w),
 \qquad 1<w<w_*.
\end{equation*}
To determine the sign of $\mathcal B(w)$, let
\begin{equation}
 S(w)=\frac{V(w)V''(w)}{[V'(w)]^3}
       -\frac{p-1}{pV'(w)},\qquad w>0,\quad w\ne1.
 \label{eq:S}
\end{equation}
Then
\begin{equation}
 \ell_1'(w)-\frac1p
 =\frac{p-1}{p}-\frac{V(w)V''(w)}{[V'(w)]^2}
 =-V'(w)S(w).
 \label{eq:ell-S}
\end{equation}
Although $S$ is not defined at $w=1$, the product on the right-hand side extends smoothly to this point, where it takes the value $1/2-1/p$. Using \eqref{eq:ell-S} and $V'(\sigma_1(w))\sigma_1'(w)=V'(w)$, we obtain
\begin{equation}
 2\mathcal B(w)=V'(w)\bigl[S(\sigma_1(w))-S(w)\bigr].
 \label{eq:B-S}
\end{equation}
Since $\ell_1$ and $\sigma_1$ are smooth near $w=1$, $\mathcal{B}(w)$ extends smoothly to $w=1$, where it takes the value
\[
 \mathcal{B}(1)=\ell_1'(1)-\frac1p=\frac12-\frac1p<0,
\]
because $\sigma_1(1)=1$ and $\sigma_1'(1)=-1$.

Substituting the expressions for $V(w)$, $V'(w)$, and $V''(w)$ into \eqref{eq:S}, we obtain
\begin{equation}
 S(w)=\frac{q-p}{pq}\frac{w^{1-2p}}{(w^{q-p}-1)^3}
 \bigl[w^{2q-p}-(q-p+1)w^q+(q-1)w^{q-p}+1-p\bigr].
 \label{eq:S-explicit}
\end{equation}

Therefore, in order to analyze the sign of $\mathcal B(w)$, we need to consider the sign of $S(w)$. This yields the following lemma.

\begin{lemma}\label{lem:S-signs}
The function $S$ has exactly one zero $w_0\in(0,1)$ and satisfies
\begin{equation}
 \begin{aligned}
 S(w)&>0 &&\text{for }\ \ 0<w<w_0,\\
 S(w)&<0 &&\text{for }\ \ w_0<w<1,\\
 S(w)&>0 &&\text{for }\ \ w>1.
 \end{aligned}
 \label{eq:S-signs}
\end{equation}
Moreover,
\[
 S'(w)<0\qquad\text{for }w\in(0,w_0)\cup(1,\infty).
\]
\end{lemma}

\begin{proof}
We first establish the assertions concerning the zeros and signs of $S$.
Set $x=w^{q-p}$ and define
\[
 f(x)=x^{1+\frac q{q-p}}-(q-p+1)x^{\frac q{q-p}}+(q-1)x+1-p.
\]
Then
\begin{equation}
 S(w)=\widehat S(x)
 =\frac{q-p}{pq}\frac{x^{\frac{1-2p}{q-p}}f(x)}{(x-1)^3}.
 \label{eq:S-hat}
\end{equation}
A direct calculation gives
\[
 f(0)=1-p<0,\qquad f(1)=f'(1)=0,\qquad f'(0)=q-1>0,
\]
and
\begin{equation}
 f''(x)=\frac{q(2q-p)}{(q-p)^2}x^{\frac q{q-p}-2}
       \left(x-\frac{p(q-p+1)}{2q-p}\right).
 \label{eq:f-second}
\end{equation}
Since $(2q-p)-p(q-p+1)=(2-p)(q-p)>0,$ we have $0<p(q-p+1)/(2q-p)<1$. It follows from \eqref{eq:f-second} that $f'$ first strictly decreases and then strictly increases. Together with $f'(0)>0$ and $f'(1)=0$, this implies that $f'$ has exactly one zero in
$(0,1)$ and is negative between this zero and $1$. Thus $f$ first strictly
increases, then strictly decreases to $f(1)=0$, and strictly increases on
$(1,\infty)$. Since $f(0)<0$, there is exactly one zero $x_0\in(0,1)$,
with $f(x)<0$ on $(0,x_0)$ and $f(x)>0$ on $(x_0,1)\cup(1,\infty)$.
Returning to $x=w^{q-p}$ in \eqref{eq:S-hat}, we obtain the unique zero
$w_0\in(0,1)$ and the signs stated in \eqref{eq:S-signs}.

We now turn to the derivative inequalities, beginning with $w>1$.
For $x=w^{q-p}$, define
\[
 R(x)=(q-p)x(x-1)f'(x)
       +\bigl[(2p-1)-(3q-p-1)x\bigr]f(x).
\]
Differentiating \eqref{eq:S-hat} with respect to $w$ yields
\[
 S'(w)=\frac{(q-p)w^{-2p}}{pq(w^{q-p}-1)^4}R(w^{q-p}).
\]
It suffices to prove $R(x)<0$ for $x>1$.
Both $f$ and $R$ are smooth near $x=1$. Using $f(1)=f'(1)=0$ and
\eqref{eq:f-second}, we obtain
\[
 \begin{aligned}
 f''(1)&=\frac{q(2-p)}{q-p},\ \
 R(1)=R'(1)=0,\\
 R''(1)&=\bigl[2(q-p)-3(q-p)\bigr]f''(1)=-q(2-p)<0.
 \end{aligned}
\]
Differentiating $R$ three times gives
\[
 R'''(x)=\frac{q}{(q-p)^3}x^{\frac p{q-p}-2}Q(x),
\]
where
\[
 \begin{aligned}
 Q(x)={}&-(q-1)(3q-2p)(2q-p)x^2
 +p(2q-p)\bigl[2(q-p)^2+(p-1)(q-p+2)\bigr]x\\
 &+p(2p-q)(q-p+1)(q-2p+1).
 \end{aligned}
\]
In particular, $Q''(x)=-2(q-1)(3q-2p)(2q-p)<0.$ Evaluating at $x=1$, we obtain
\[
 \begin{aligned}
 Q'(1)&=-(2q-p)(q-p)
        \bigl[2(3-p)(q-p)+(p-1)(8-p)+2\bigr]<0,\\
 Q(1)&=-3(2-p)(p+q-1)(q-p)^2<0.
 \end{aligned}
\]
Since $Q''<0$, the mean value theorem gives $Q'(x)<Q'(1)<0$ for $x>1$, and hence
$Q(x)<Q(1)<0$. Therefore $R'''(x)<0$ for $x>1$. Applying the mean value
theorem successively, for $x>1$, we obtain
\[
 \begin{aligned}
 R''(x)<R''(1)=-q(2-p)<0,\ \
 R'(x)<R'(1)=0,\ \
 R(x)<R(1)=0.
 \end{aligned}
\]
Consequently, $S'(w)<0$ for all $w>1$.

It remains to prove that $S'(w)<0$ for $0<w<w_0$. Set $d=q-p, \ r=\frac pd, \ y=1-w^d.$ For $0<w<1$, we have $0<y<1$ and $\frac{\mathrm{d}y}{\mathrm{d}w}
 =-d\,w^{d-1}<0.$
Substituting $w^d=1-y$ into \eqref{eq:S-explicit}, we obtain
\[
 S(w)=\frac{d}{pq}(1-y)^{-\frac{p-1}{d}}K(y),
\]
where
\[
 K(y):=
 \frac{\bigl[-d+(q-1)y\bigr](1-y)^{-r}
       +d+(1-d)y-y^2}{y^3}.
\]
We shall prove that, for every $y\in(0,1)$,
$K(y)>0$ implies $K'(y)>0$.
Using the binomial expansion
\[
 (1-y)^{-r}=\sum_{n=0}^{\infty}\frac{(r)_n}{n!}y^n,
 \qquad 0<y<1,
\]
where $(r)_0=1$ and $(r)_n=r(r+1)\cdots(r+n-1)$ for $n\geq1$, we obtain
\[
 K(y)=-\frac Ay+
       \sum_{k=0}^{\infty}a_k\bigl[(p-1)k+p+q-3\bigr]y^k,
\]
with
\[
 A=\frac{(2-p)(r+1)}2>0,\qquad
 a_k=\frac{(r)_{k+2}}{(k+3)!}>0.
\]
Indeed, the constant and linear terms in the numerator of $K$ cancel,
its quadratic coefficient is $-A$, and its coefficient of $y^n$ for
$n\geq3$ is $\frac{(r)_{n-1}}{n!}\bigl[(p-1)n+d-p\bigr].$ The resulting series can be differentiated term by term for $0<y<1$. If $p+q\geq3$, then
\[
 K'(y)=\frac A{y^2}+
       \sum_{k=1}^{\infty}ka_k\bigl[(p-1)k+p+q-3\bigr]y^{k-1}>0.
\]
Now, suppose that $p+q<3$ and set $\lambda=\frac{3-p-q}{p-1}>0.$ Then
\[
 K(y)=-\frac Ay+(p-1)\sum_{k=0}^{\infty}a_k(k-\lambda)y^k.
\]
In $yK'(y)-\lambda K(y)$, the coefficient of $y^k$ in this series is
multiplied by $k-\lambda$ and becomes
$(p-1)a_k(k-\lambda)^2\geq0$. Consequently,
\[
 yK'(y)-\lambda K(y)
 =\frac{(1+\lambda)A}{y}
 +(p-1)\sum_{k=0}^{\infty}a_k(k-\lambda)^2y^k>0.
\]
Since $\lambda>0$, it follows that $K'(y)>0$ whenever $K(y)>0$.

If $0<w<w_0$, then $S(w)>0$, so $K(y)>0$ and hence $K'(y)>0$. Thus
\[
 \begin{aligned}
 \frac d{dy}\left[(1-y)^{-\frac{p-1}{d}}K(y)\right]
 &=(1-y)^{-\frac{p-1}{d}}
    \left[K'(y)+\frac{p-1}{d(1-y)}K(y)\right]>0.
 \end{aligned}
\]
Since $dy/dw<0$, we conclude that $S'(w)<0$ for $0<w<w_0$. Thus, we have completed the proof of Lemma \ref{lem:S-signs}. The sign properties of $S(w)$ are illustrated in Figure~\ref{fig:auxiliaryS}.

\end{proof}
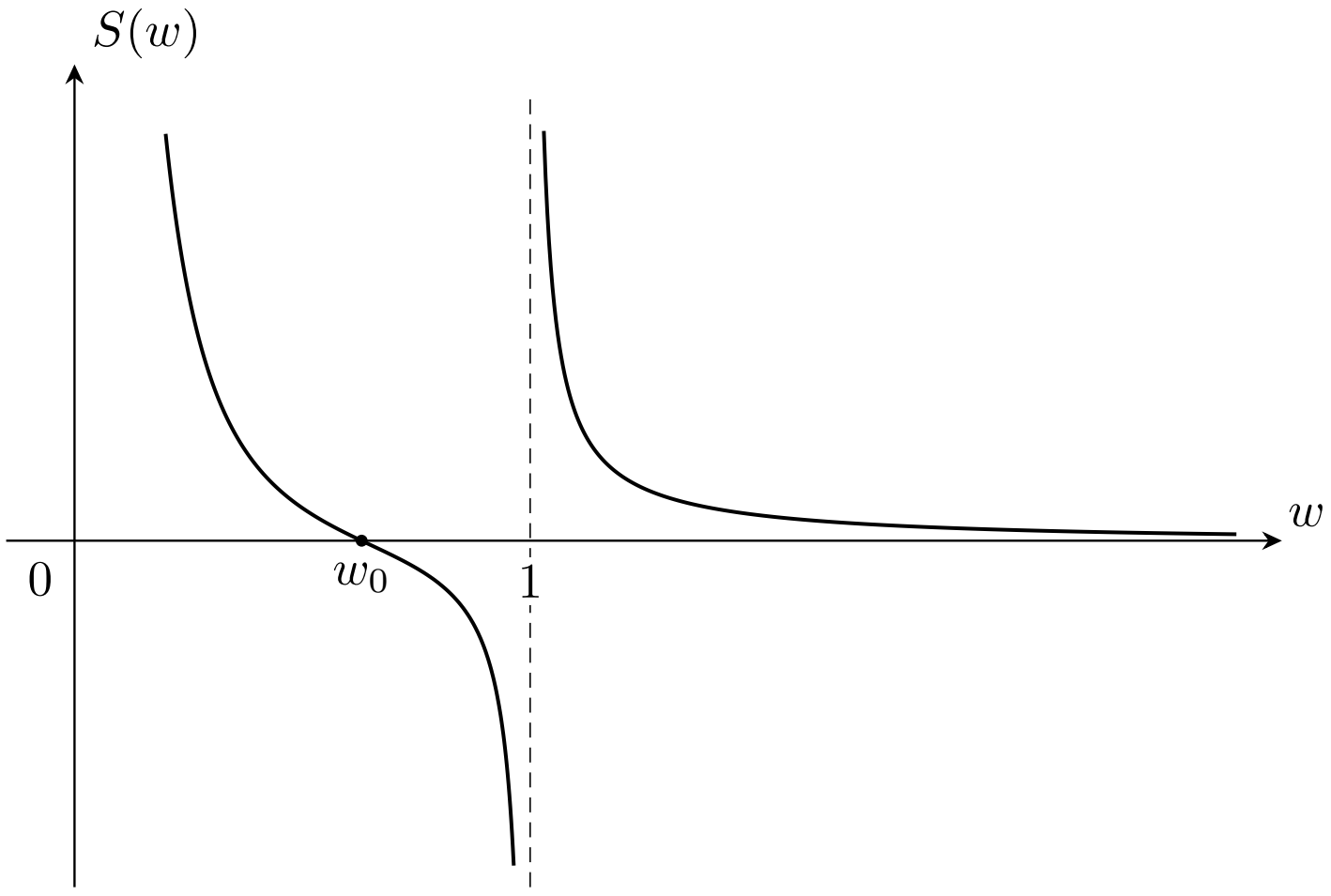
\begin{figure}[htbp]
\centering
\begin{tikzpicture}[font=\small]
\begin{axis}[
  scale only axis,
  width=0.62\textwidth,
  height=0.40\textwidth,
  xmin=-0.15,
  xmax=2.65,
  ymin=-3.2,
  ymax=4.4,
  axis lines=middle,
  axis line style={
    line width=0.45pt,
    -{Stealth[length=4pt,width=3.7pt]}
  },
  xtick=\empty,
  ytick=\empty,
  clip=false,
  every axis plot/.append style={
    black,
    line width=0.75pt
  },
]
\draw[black,densely dashed,line width=0.3pt]
  (axis cs:1,-3.2) -- (axis cs:1,4.15);
\addplot[domain=0.20:0.964,samples=401]
  {(2*x^(3/2)-1)/(6*x^2*(x^(3/2)-1))};
\addplot[domain=1.03:2.55,samples=401]
  {(2*x^(3/2)-1)/(6*x^2*(x^(3/2)-1))};
\pgfmathsetmacro{\auxiliaryZero}{2^(-2/3)}
\fill[black] (axis cs:\auxiliaryZero,0) circle[radius=1.2pt];
\node[anchor=south west,inner sep=1pt]
  at (axis cs:0.025,4.4) {$S(w)$};
\node[anchor=south west,inner sep=1pt]
  at (axis cs:2.65,0.08) {$w$};
\node[anchor=north east,inner sep=1pt]
  at (axis cs:-0.035,-0.15) {$0$};
\node[anchor=north,inner sep=1pt]
  at (axis cs:\auxiliaryZero,-0.15) {$w_0$};
\node[anchor=north,inner sep=1.5pt,fill=white]
  at (axis cs:1,-0.15) {$1$};
\end{axis}
\end{tikzpicture}
\caption{A sketch of $S(w)$.}
\label{fig:auxiliaryS}
\end{figure}

To analyze the sign of $T'(E)$, we present the following proposition.
\begin{proposition}\label{prop:B}
The function $\mathcal B(w)$ has exactly one zero on $(1,w_*)$, denoted by $\rho$,
and $\rho\in(\sigma_1(w_0),w_*)$. Moreover,
\begin{equation}
 \mathcal B(w)<0\quad(1<w<\rho),\qquad \mathcal B(w)>0\quad(\rho<w<w_*),
 \label{eq:B-signs}
\end{equation}
and
\begin{equation}
 \left(\frac{\mathcal B(w)}{V'(w)}\right)'>0,\qquad \rho<w<w_*.
 \label{eq:B-ratio}
\end{equation}
\end{proposition}

\begin{proof}
Let $w_0$ be the zero of $S(w)$ given by Lemma~\ref{lem:S-signs}.
Since $V'(w)>0$ on $(1,w_*)$, $\mathcal B(w)$ and $\mathcal B(w)/V'(w)$ have the same signs and zeros.
If $1<w\leq\sigma_1(w_0)$, then $w_0\leq\sigma_1(w)<1$.
Lemma~\ref{lem:S-signs} gives $S(\sigma_1(w))\leq0<S(w)$.
Hence \eqref{eq:B-S} implies
\[
 \mathcal B(w)<0,\qquad 1<w\leq\sigma_1(w_0).
\]
If $\sigma_1(w_0)<w<w_*$, then $0<\sigma_1(w)<w_0$, so
Lemma~\ref{lem:S-signs} gives $S'(\sigma_1(w))<0$ and $S'(w)<0$.
Together with $\sigma_1'(w)<0$, this yields
\begin{equation*}
 2\left(\frac{\mathcal B(w)}{V'(w)}\right)'
 =S'(\sigma_1(w))\sigma_1'(w)-S'(w)>0.
\end{equation*}
We have
\[
 \lim_{u\to0^+}V(u)=E_*,
 \qquad
 \lim_{u\to0^+}\frac{V'(u)}{u^{p-1}}=-1,
 \qquad
 \lim_{u\to0^+}\frac{V''(u)}{u^{p-2}}=-(p-1).
\]
These limits give
\[
 \lim_{u\to0^+}u^{2p-1}S(u)=(p-1)E_*>0.
\]
Since $2p-1>0$, it follows that $\lim_{u\to0^+}S(u)=+\infty.$ Moreover, $\sigma_1(w)\to0^+$ as $w\to w_*^-$,
and $S$ is continuous at $w_*$. Therefore,
\[
 \lim_{w\to w_*^-}S(\sigma_1(w))=+\infty,
 \qquad
 \lim_{w\to w_*^-}S(w)=S(w_*)\in\mathbb R.
\]
Equation~\eqref{eq:B-S} then yields
\[
 \lim_{w\to w_*^-}\frac{\mathcal B(w)}{V'(w)}
 =+\infty.
\]
Thus $\mathcal B(w)/V'(w)$ is negative at $\sigma_1(w_0)$, strictly increasing on
$(\sigma_1(w_0),w_*)$, and tends to $+\infty$ at $w_*$. It therefore has
exactly one zero $\rho\in(\sigma_1(w_0),w_*)$.
Since $\mathcal B(w)<0$ on $(1,\sigma_1(w_0)]$ and $V'(w)>0$ on $(1,w_*)$, this is also
the unique zero of $\mathcal B(w)$ on $(1,w_*)$.
The sign properties \eqref{eq:B-signs} and the derivative inequality
\eqref{eq:B-ratio} follow.
\end{proof}

\section{Proof of Theorem~\ref{thm:main}}
\begin{proof}
We adapt the method used in the proof of
\cite[Theorem~2.3]{LCS2018} to study the zeros of $ET'(E)$.
The key idea is to split its integral representation at the
unique zero of $\mathcal B(w)$ and establish the strict monotonicity
of $ET'(E)$ above the corresponding energy level. Let $\rho$ be given by Proposition~\ref{prop:B}, and set
\begin{equation*}
 E_1:=V(\rho),\qquad I_E:=\{w\in(1,w_*):V(w)<E\}.
\end{equation*}
On $Q_1\cap\gamma_E$, we have
$G'(z)=(p')^{1/p}(E-V(w))^{1/p}$. Hence Lemma~\ref{lem:period} gives
\begin{equation}
 \frac{(p')^{1/p}}4ET'(E)
 =\int_{I_E}\mathcal B(w)(E-V(w))^{-1/p}\,dw.
 \label{eq:ET}
\end{equation}
If $0<E\leq E_1$, then $I_E\subset(1,\rho)$.
By \eqref{eq:B-signs}, $T'(E)<0$ for $0<E\leq E_1.$
Now let $E_1<E<E_*$. Split the integral in \eqref{eq:ET} at $\rho$.
In the second part, use
\[
 \frac d{dw}(E-V(w))^{1-1/p}
 =-\left(1-\frac1p\right)V'(w)(E-V(w))^{-1/p}.
\]
Integration by parts gives
\begin{equation}
\begin{split}
 \frac{(p')^{1/p}}4ET'(E)
 ={}&\int_1^\rho \mathcal B(w)(E-V(w))^{-1/p}\,dw\\
 &+\frac p{p-1}\int_{I_E\cap(\rho,w_*)}
       \left(\frac{\mathcal B(w)}{V'(w)}\right)'
       (E-V(w))^{1-1/p}\,dw.
\end{split}
 \label{eq:ET-parts}
\end{equation}
The boundary term at $\rho$ vanishes because $\mathcal B(\rho)=0$.
At the other endpoint it vanishes because $1-1/p>0$ and $\mathcal B/V'$ remains
bounded for each fixed $E<E_*$. To justify differentiation of \eqref{eq:ET-parts}, apply the change of variables $v=V(w)$ to the second integral. Since $V'(w)>0$ for $w>\rho$,
the resulting integral has the form $\int_{E_1}^{E} A(v)(E-v)^{1-1/p}\,dv,$ where $A$ is smooth on $[E_1,E_*)$.
The integrand vanishes at the upper endpoint, and the
differentiated kernel $(E-v)^{-1/p}$ is locally integrable
because $p>1$. The first integral can be differentiated
directly since $E>E_1$.
Differentiating \eqref{eq:ET-parts}, we obtain
\begin{equation}\label{eq:ET-increasing}
\begin{split}
 \frac{(p')^{1/p}}4\frac d{dE}\bigl(ET'(E)\bigr)
 ={}&-\frac1p\int_1^\rho \mathcal B(w)(E-V(w))^{-1/p-1}\,dw\\
 &+\int_{I_E\cap(\rho,w_*)}
       \left(\frac{\mathcal B(w)}{V'(w)}\right)'
       (E-V(w))^{-1/p}\,dw>0.
\end{split}
\end{equation}
The first term is strictly positive by \eqref{eq:B-signs}, and the second
is strictly positive by \eqref{eq:B-ratio}.

We have proved that $ET'(E)$ is negative on $(0,E_1]$ and strictly
increasing on $(E_1,E_*)$. Since $E>0$, $T'$ has at most one zero.
By the arguments in the proof of \cite[Lemma~3.1]{DGM26}, we have $\lim_{E\to0^+}T(E)=\lim_{E\to E_*^-}T(E)=+\infty.$
Although $V$ is not of class $C^2$ at $w=0$, those arguments
remain applicable: the small-energy asymptotics only require
smoothness near the nondegenerate minimum $w=1$, while the
outer-boundary argument applies since
$E_*-V(w)\sim w^p/p$ as $w\to0^+$.
It therefore attains a global minimum at some $E_c\in(0,E_*)$, where
$T'(E_c)=0$. This critical point is unique and $E_c>E_1$.
In fact, with $E_0:=V(w_0)$, the inequality $\rho>\sigma_1(w_0)$ gives $ 0<E_0<E_1<E_c<E_*.$
The sign and monotonicity properties of $ET'(E)$ now imply
\begin{equation*}
 T'(E)<0\quad(0<E<E_c),\qquad T'(E)>0\quad(E_c<E<E_*).
\end{equation*}
Finally, evaluating \eqref{eq:ET-increasing} at $E=E_c$, we obtain
\[
 0<
 \left.\frac d{dE}\bigl(ET'(E)\bigr)\right|_{E=E_c}
 =T'(E_c)+E_cT''(E_c)=E_cT''(E_c).
\]
Thus $T''(E_c)>0.$ This completes the proof of Theorem~\ref{thm:main}.
\end{proof}

\section*{Acknowledgement}
The first and second authors are supported by the National Natural Science Foundation of China (No. 12571192).
The third author is supported by the National Natural Science Foundation of China (No. 124B2006).


\noindent\textbf{Data Availability.} No datasets were generated or analysed during the current study.


\noindent\textbf{Conflicts of Interest.} The authors declare that they have no conflicts of interests regarding the publication of this paper.

\noindent\textbf{Declaration on the Use of AI.} This manuscript was not generated by AI. The authors take full responsibility for its content, including the mathematical
arguments and the accuracy of the references.

\end{document}